\documentclass[12pt]{amsart}
\usepackage{graphicx} 
\usepackage{amsmath}
\usepackage{array}
\usepackage{amscd}
\usepackage{amssymb}
\usepackage{amsthm}
\usepackage{xspace}
\usepackage{verbatim}
\usepackage{syntonly}
\usepackage{hyperref}
\usepackage{indentfirst}
\usepackage{mdframed}
\usepackage{amssymb}
\usepackage{tikz}
\usepackage{enumitem}
\usepackage{stmaryrd}
\usepackage{quiver}
\usepackage{yhmath}
\usepackage{mathtools}

\usepackage{setspace}
\usepackage{fullpage}

\theoremstyle{plain}
\newtheorem{thm}{Theorem}                 
\newtheorem{lem}{Lemma}[section]            
\newtheorem{prop}[lem]{Proposition}  

\theoremstyle{definition}
\newtheorem{defn}[lem]{Definition}
\newtheorem{ex}[lem]{Example}

\theoremstyle{remark}
\newtheorem{rmk}[lem]{Remark}

\newenvironment{pf}
{\begin{proof}} {\end{proof}}

\renewcommand{\bf}[1]{\textbf{#1}}

\newcommand{\R}{\mathbb{R}}

\newcommand{\CC}{\mathcal{C}}

\newcommand{\UU}{\mathcal{U}}

\newcommand{\KK}{\mathcal{K}}
\newcommand{\Z}{\mathbb{Z}}

\newcommand{\conc}{\textsf{Conc}}
\newcommand{\tang}{\textsf{Tang}}
\newcommand{\hr}{\hookrightarrow}
\newcommand{\es}{\emptyset}
\newcommand{\ve}{\varepsilon}
\newcommand{\vt}{\vartheta}
\newcommand{\vp}{\varphi}
\newcommand{\id}{\text{Id}}
\newcommand{\link}{\textsf{Link}}
\newcommand{\knot}{\textsf{Knot}}
\newcommand{\satl}{\textsf{Satl}}

\newcommand{\x}{\times}

\newcommand{\tr}{\text{Tr}}

\newcommand{\fr}{{\text{fr}}}

\title{Concordance Bicategories and Categorified Satellite Operators}

\date{\today}

\author{Chris Boehlert}
\address{Department of Mathematical Sciences, Montana State University, Bozeman 59717 USA}
\email{christopherboehlert@montana.edu}

\author{Ryan Grady}
\address{Department of Mathematical Sciences, Montana State University, Bozeman 59717 USA}
\email{ryan.grady1@montana.edu}

\begin{document}

\maketitle

\begin{abstract}
    We introduce the notion of a concordance bicategory in dimension one which sits in between the classical bordism bicategory and tangle category. This concordance bicategory encodes the classical knot concordance group via path components of a hom-category at the top.  Multiple variants of the concordance bicategory are introduced. One such variant allows for the categorification of the satellite action on knot concordance. 
\end{abstract}

\tableofcontents

\setstretch{1.3}

\section{Introduction}

Since at least the work of Fox and Milnor \cite{FoxMilnor}, it has been known that there are interesting equivalence relations on knots beyond isotopy, in particular, that of concordance.  A concordance is a genus zero knot cobordism. Fox and Milnor showed that knots equipped with the connect sum operation form an Abelian group when considered up to concordance; the analogous statement is false if one insists on isotopy.  The study of this \emph{knot concordance group} (we focus on the smooth category), $\CC$, has motivated progress in low dimensional topology for the past sixty years.

While the complete structure of $\CC$ is unknown, it was shown fairly early on to be of infinite rank by Murasugi \cite{Murasugi} and Tristram \cite{Tristram}. See also   Endo \cite{Endo} who proved (smooth) independence of an infinite family of pretzel knots.
There has been renewed recent interest in the group $\CC$, often using the key tools of \emph{satellite operators}.  Given a (pattern) knot, $P \colon S^1 \hr S^1 \times D^2$, in the solid torus, one obtains a function $P \colon \CC \to \CC$.  Another proof of the infinite rank of $\CC$ was given by Hedden and Kirk using the Whitehead double pattern \cite{HeddenKirk}; standard tools are instanton moduli spaces and knot Floer homologies, see the related work of Hom \cite{Hom14}. 

Interestingly, the satellite operators $P \colon \CC \to \CC$ almost never respect the group structure, i.e., for most patterns, the induced function is not a group homomorphism.  Ten years ago, Hedden conjectured that the only satellite operators that are homomorphisms are the zero map, the identity, and orientation reversal \cite{Hedden}, see also \cite{HPC}. For a discussion of recent progress on Hedden's conjecture, see the work of Johanningsmeier, Kim, and Miller \cite{JKM}.

One approach to study the knot concordance group is to add additional structure or change the setting.  For instance, in \cite{Davis_2016}, Davis and Ray organize patterns into a monoid and show that the satellite operator construction can be understood as an action of this monoid on the knot concordance group. (Actually, the authors do substantially more and  improve
the monoid action to an honest group action on knot concordance by introducing a generalized notion of concordance.)  Similarly, Friedl, Nagel, Orson, and Powell \cite{FNOP} add framing data and consider the topological concordance group. These actions are one of the motivations for our current work.

In this article, we categorify the action of Davis and Ray, see Section \ref{sect:satellite}. Along the way we define various bicategories of tangles and concordances.  As we discuss in the next subsection, our bicategories are very similar to those that have appeared in the literature to date.  The relevant structure for categorified satellite action is the \emph{framed concordance bicategory}, see Section \ref{sect:framed}.  The category of morphisms with one connected component and no boundary, $\knot^\nu_c$, encodes framed knots and concordances between them.

We also define a monoidal category of (framed) satellite patterns $\satl^\nu$.  The main theorem is then the construction of a monoidal functor $\satl^\nu \to \mathrm{End}(\knot^\nu_c)$ which decategorifies to the monoid action of Davis and Ray.  Here, we decategorify by passing to connected components, i.e., take $\pi_0$ of the categories. Hence, we show that $\pi_0 (\knot^\nu_c) \cong \CC \oplus \mathbb{Z}.$  This computation builds on the unframed computation of Section \ref{sect:group}.

Another motivation for the present article was the work of Sunukjian \cite{sunukjian20190concordance2knots} relating the Rokhlin invariant to a more refined notion of concordance: 0-concordance.  We define a bicategory encoding 0-concordance in Section \ref{sect:zero}.  This bicategory is critical to our interpretation of the Rokhlin invariant as an extended (twisted) topological field theory which will appear in future work.

\subsection{Comparison to existent bicategories of tangles}

The earliest attempt to define a bicategory of tangles was by Fischer in the early 1990s \cite{Fischer94}. It was quickly realized the proposed vertical composition of 2-morphisms was not actually well-defined; the key obstruction was that the space of tangles isotopic to a given reference tangle is not necessarily simply connected.  

This issue was first resolved by Kharlamov and Turaev \cite{KharlamovTuraev}, and around the same time Baez and Langford \cite{BaezLangford}.  The Kharlamov--Turaev approach used ``weakly generic" tangles as 1-morphisms, which were tangles up to isotopies compatible with a certain height function on the cube.  The Baez--Langford approach, based on the diagrammatic work of Carter, Rieger, and Saito \cite{CRS}, used a slightly more restrictive equivalence relation on tangles which corresponded to planar diagrams of tangles with an ordering on the local extrema (in the $z$-direction).
In all these approaches, 2-morphisms were always surfaces with corners up to isotopy.

The first difference in our approach is that our 1-morphisms are honest tangles, not tangles up to isotopy.  The first bicategory we introduce, $\tang_1$, then records the isotopy data as 2-morphisms (up to higher isotopy). The second bicategory we introduce, $\conc_1$, weakens the notion of isotopy to that of concordance (up to isotopy). So, at the level of 2-morphisms, $\conc_1$, is like the genus zero part of the space of 2-morphsims of the bicategories from the 90s.  

A bicategory of tangles similar to $\conc_1$ was outlined in more recent work of Cimasoni and Conway \cite{CimasoniConway}, which they denoted ${\mathcal Tang}_1$.  In fact, $\conc_1 \hookrightarrow {\mathcal Tang}_1$ is the identity on objects and 1-morphisms, and the inclusion of genus zero 2-morphisms into more general surfaces considered as 2-morphisms (it's not a full 2-functor). In the present article, we add many details to the sketch of Cimasoni and Conway, prove several properties of $\conc_1$, and construct several variations which encode normal framings and 0-concordance.

Finally, motivated by TQFT, recently various $\infty$-categorical models for tangles have arisen.  These ideas were already present in \cite{BaezLangford}, further elucidated by Baez and Dolan in \cite{BaezDolan}, and given a huge highlight in the work of Lurie \cite{Lurie} (and Lurie's unpublished joint work with Hopkins).  Recently, Ayala and Francis built upon this work and proved the \emph{Tangle Hypothesis} in dimension one \cite{AyalaFrancis}.  In their work, Ayala and Francis define an $(\infty,1)$-category $\mathsf{Bord}_1^{\text{fr}}(\R^2)$.  Our bicategory $\tang_1^\nu$ is a  bicategorical analog, while $\conc_1^\nu$ allows non-invertible 2-morphisms. 

\subsection*{Acknowledgments}
The authors thank David Ayala, Ryan Budney, and Maggie Miller for helpful comments throughout various stages of this project.
	CB was sponsored in part by the Air Force Research Laboratory under Agreement Number FA8750-24-1-1019. The U.S.~Government is authorized to reproduce and distribute reprints for government purposes not withstanding any copyright notation thereon. Any opinions, findings, and conclusions or recommendations expressed in this material are those of the authors and do not necessarily reflect the view of the funder. RG is supported by the Simons Foundation under Travel Support/Collaboration 9966728.

    \subsection*{Declaration of generative AI use}
   Claude Opus 5.6 was used to check a preliminary draft and to survey the literature. It
   identified errors in earlier versions of Section 4 and Theorem 3, and suggested corrections, which the authors have modified (and verified).

\section{Preliminaries: concordance and satellites}

Let us briefly recall some important definitions and constructions.

\begin{defn}
    A \emph{knot concordance} between two oriented knots $K_0,K_1: S^1\hookrightarrow X$ in 3-manifold $X$ is an embedding of an annulus $\Sigma: S^1\x I\hr X\x I$, such that 
    $$\Sigma(S^1\x\{0\})=K_0\x\{0\}\quad \Sigma(S^1\x\{1\})=K_1\x\{1\}$$
    Another way to state this condition is that the boundary of the image $\Sigma(S^1\x I)\subset X \times I
    $ is $$-K_0\x\{0\}\sqcup K_1\x\{1\}$$ where $-K_0$ is the knot $K_0$ with reversed orientation.
\end{defn}


Note that every isotopy between knots induces a concordance.

 \begin{defn}
        Let $\phi:S^1 \times I\to X$ be an isotopy of embeddings $K_0,K_1:S^1 \hr X$. The \emph{trace concordance} $\tr(\phi)$ is the  embedding of the manifold $S^1\times I$ produced by ``sweeping out" the isotopy $\phi$ in this extra dimension,  producing a concordance of $K_0$ and $K_1$ in $X\times I$. Explicitly, $\tr(\phi):S^1\times I\hr X\times I$ by $(m,t)\mapsto (\phi(m,t),t)$.
    \end{defn}

The notion of concordance easily extends to links.
\begin{defn}
    A \emph{link concordance} between two oriented $k$-component links $L_0,L_1$ in 3-manifold $X$ is an embedding $\Sigma: (S^1\x I)^{\sqcup k}\hookrightarrow X\x I$ such that the boundary of the image of $\Sigma$ is 
    \[ -L_0\x \{0\}\sqcup L_1\x \{1\}\]
    
\end{defn}

Moreover, concordance and traces of isotopies makes sense for general embeddings of manifolds $M \hr N$.  In Section \ref{sect:conc1}, we will use concordances between manifolds with boundary/corners.

 The existence of a concordance between two knots determines an equivalence relation on the set of knots which differs from that of isotopy. Concordance is a looser equivalence relation than isotopy in the sense that isotopy implies concordance but not the other way around. Crucially, concordance is not so loose as homeomorphism, under which all knots are equivalent.
 
  Furthermore, the set of concordance classes of knots $\CC$ admits a binary operation, knot connect sum $\#$, which was shown by Milnor and Fox \cite{FoxMilnor} to be well-defined on concordance classes. Under this operation $\CC$ forms an abelian group.

\begin{defn}
    The \emph{knot concordance group} $(\CC,\#)$ is the set \{$K:S^1\hr S^3\}$ of oriented knots in the 3-sphere modulo the relation
    \[K\sim_c K' \text{ iff there exists a concordance connecting $K$ and $K'$} \]
    This quotient set is then endowed with the binary operation $\#$ knot connect sum. Under this operation, the concordance class of the unknot $[U]$ is the identity element and the inverse for any concordance class $[K]$ is $[-K]$, where $-K$ is the mirror image of $K$ with reversed orientation.
\end{defn}

\begin{defn}
    A knot $K$ is called \emph{slice} if $K\in [U]$.
\end{defn}

 Despite being known for nearly 60 years, the knot concordance group remains mysterious to this day, with many open conjectures yet to be solved. One common approach to studying this group is via satellite knots.
 
 \begin{defn}
     Let $K:S^1\hr S^3$ be a knot, and $\nu K$ a closed tubular neighborhood of $K$. Let $P:S^1\hookrightarrow V=S^1\x D^2$ be a pattern in the solid torus. The preferred longitude  of $V$ is $\ell(V)=S^1\x 1$ and the meridian is $m(V)=1\x \partial D^2$, respectively. The preferred longitude of $\nu K$ is determined by the unique push-off of $K$ that has linking number zero with $K$. The meridian of $K$ is denoted $m(K)$. Finally, let $h:V\to \nu K$ be a homeomorphism that identifies $\ell(V)\sim\ell(\nu K)$ and $m(V)\sim m(\nu K)$. The image $h(P):=PK$ is the \emph{satellite knot} whose companion is $K$ with pattern $P$.
     \end{defn}

     \begin{rmk}
         This operation as defined is only well-defined up to isotopy, as both the tubular neighborhood $\nu K$ and the preferred longitude of $\nu K$ are only determined up to isotopy without specification of additional data. This will be revisited in Section \ref{sect:framed}.
     \end{rmk}

Given a fixed pattern $P$ one gets a well-defined \textit{satellite operator} $\vp_P:\KK \to \KK$ on the set of isotopy classes of knots $\KK$, that sends every knot $K$ to the satellite knot $PK$. Moreover, this descends to a well-defined map on concordance classes, that we will also denote with $\vp_P$.

\begin{prop} \label{PSigma constr}
    For any fixed satellite pattern $P:S^1\hr S^1\x D^2$ the corresponding satellite operator $\vp_P:\CC\to \CC$ is well-defined.
\end{prop}
\begin{pf}
    Let $K,K'$ be two knots in $S^3$ and $P \colon S^1\hr S^1\x D^2$ a pattern. We want to show that if $K\sim_c K'$ then necessarily $PK\sim_c PK'$. This is done by constructing a concordance between $PK$ and $PK'$ from a fixed concordance between $K$ and $K'$ as follows.  Let $\Sigma$ be a fixed concordance between $K$ and $K'$. The closed tubular neighborhood $\Sigma$, denoted $\nu \Sigma$ constitutes a concordance between the closed tubular neighborhoods of $K$ and $K'$, denoted $\nu K,\nu K'$. In particular, $\nu \Sigma$ is diffeomorphic to $(S^1\x D^2)\x I$. The exterior of $\Sigma$, $E(\Sigma)=(S^3\x I)\setminus\text{int}(\nu \Sigma)$ can be glued to the cylinder $V\x I$ containing $P(S^1)\x I$. 
   Since the $0$-framings of $K$ and $K’$ have equal framing numbers, they extend to a
   framing of $\Sigma$. Choose one such extension and use it to glue $V\times I$ to
   $E(\Sigma)$. At the two ends this restricts to the gluings that define $PK$ and $PK’$. The resulting concordance between $PK$ and $PK'$ is image of $P(S^1)\x I$ after gluing $V\x I $ to $E(\Sigma)$.
\end{pf}



\section{Tangle and concordance bicategories}

\subsection{The tangle bicategory: $\tang_1$} \label{tang def}

We will first introduce the bicategorical extension of the standard tangle category and then construct the concordance bicategory. In what follows, all compositions will be read from left to right unless otherwise stated.

    The bicategory $\tang_1$ of smooth oriented, unframed 1-tangles consists of the following:
    \begin{itemize}
        \item The objects are finite, possibly empty, sequences $\eta:=\{\eta_i\}$ of points $\eta_i$ located at $(\frac{i}{n+1},\frac{1}{2})\in [0,1]^2$. Each point is labeled with $\pm 1$, indicating positive or negative orientation.
        
        \item For every pair of objects $\eta :=\{\eta_i\}_{i=1}^n, \ve:=\{\varepsilon_k\}_{k=1}^m$ there is a category $\tang_1(\eta, \ve)$. An object of which is a tangle, $T:\eta\to \ve$, a pair consisting of the cube $I^3$, and an embedded 1-submanifold whose boundary is
        \[\coprod_{k=1}^m \left(\frac{k}{m+1},\frac{1}{2},1\right)-\coprod_{i=1}^n \left(\frac{i}{n+1},\frac{1}{2},0\right)\]

        
          The morphisms of $\tang_1(\eta, \ve)$ are isotopies of such 1-submanifolds, rel boundary, taken up to higher isotopy. We require tangles to be vertical near $I^2\times\{0,1\}$. For any two tangles
   $T,P \colon \eta\to\varepsilon$, an isotopy is a smooth map $H:I^3\times I\to I^3$ such that each
   $H_t$ is a diffeomorphism that is the identity near $\partial I^3$, $H_0=\mathrm{Id}_{I^3}$,
   $H_1(T)=P$ as oriented submanifolds, and $H_t$ is constant in $t$ near $t=0$ and $t=1$. We can think of this as a smooth family of tangles connecting $T$ and $P$, in other words, a path in a corresponding embedding space. All isotopies are only considered up to higher isotopy, i.e., two isotopies $H,G$ are equivalent if there exists a smooth map
        $$\Psi: (I^3\times I)\times I\to I^3$$ such that $\Psi_0=H$ and $\Psi_1=G$ and $\Psi_s$ is an isotopy between $T$ and $P$ for all $s\in [0,1]$. 

        Vertical composition of 2-morphisms
         \[\begin{tikzcd}
                	\eta && \varepsilon
                	\arrow[""{name=0, anchor=center, inner sep=0}, "P"{description, pos=0.3}, from=1-1, to=1-3]
                	\arrow[""{name=1, anchor=center, inner sep=0}, "Q"{description, pos=0.3}, curve={height=24pt}, from=1-1, to=1-3]
                	\arrow[""{name=2, anchor=center, inner sep=0}, "T"{description, pos=0.3}, curve={height=-24pt}, from=1-1, to=1-3]
                	\arrow["H", between={0.2}{0.8}, Rightarrow, from=2, to=0]
                	\arrow["G", between={0.2}{0.8}, Rightarrow, from=0, to=1]
                \end{tikzcd}\]
        is denoted with $H\cdot G$, read left to right. This is given by the composition in the hom-category $\tang_1(\eta,\ve)$ and is defined as the concatenation of isotopies in the $t$-direction. Specifically, given two isotopies $H,G$ the concatenation is
        \[H\cdot G(x,y,z,t)=\begin{cases}
            H(x,y,z,2t) & t\in [0,1/2]\\
            G(H(x,y,z,1),2t-1) & t\in [1/2,1]
        \end{cases}\]
        giving a representative of the isotopy class $H\cdot G$.
        Concatenation of isotopies is associative up to higher isotopy (determined by rescaling $I_t$), which gives the equality $(HG)F=H(GF)$ for any three composable isotopies.

        \item For every triple of objects $\eta, \ve , \vartheta$ a composition functor
        \[c:\tang_1(\eta,\ve)\x \tang_1(\ve,\vt)\to \tang_1(\eta,\vt)\]
        \[(T,P)\mapsto TP \quad \]
        \[(H,G)\mapsto H\ast G\quad \]
        Composition of tangles $(T,P)\mapsto TP$, read left to right, is by gluing the squares containing $\ve$ and then shrinking down by a factor of 2.

         Horizontal composition of 2-morphisms
        \[\begin{tikzcd}
            	\eta && \ve && \vt
            	\arrow[""{name=0, anchor=center, inner sep=0}, "P"{description}, curve={height=18pt}, from=1-1, to=1-3]
            	\arrow[""{name=1, anchor=center, inner sep=0}, "T"{description}, curve={height=-18pt}, from=1-1, to=1-3]
            	\arrow[""{name=2, anchor=center, inner sep=0}, "{T'}"{description}, curve={height=-18pt}, from=1-3, to=1-5]
            	\arrow[""{name=3, anchor=center, inner sep=0}, "{P'}"{description}, curve={height=18pt}, from=1-3, to=1-5]
            	\arrow["H", between={0.2}{0.8}, Rightarrow, from=1, to=0]
            	\arrow["{H '}", between={0.2}{0.8}, Rightarrow, from=2, to=3]
            \end{tikzcd}\]
            denoted $H\ast H'$, read left to right, is given by concatenation of isotopies in the $z$-direction. Let $\sigma_0 (x,y,z)=(x,y,z/2)$ and $\sigma_1 (x,y,z) = (x,y, (z+1)/2)$, then the concatenation is
            \[
   (H*H’)_t=
   \begin{cases}
   \sigma_0\circ H_t\circ\sigma_0^{-1} & z\in[0,1/2]\\
   \sigma_1\circ H’_t\circ\sigma_1^{-1} & z\in[1/2,1]
   \end{cases}
   \]
            Now because tangles are trivial near the top and bottom of the cube, the isotopies between tangles are also trivial in neighborhoods near the top and bottom of the cube.

            The vertical and horizontal composition of 2-morphisms satisfy the interchange relation
           \[
\begin{aligned}
\big((H\cdot G)*(H'\cdot G')\big)_t
&=
\begin{cases}
\sigma_0\circ H_{2t}\circ\sigma_0^{-1} & z\in[0,1/2],\ t\in[0,1/2]\\
\sigma_1\circ H'_{2t}\circ\sigma_1^{-1} & z\in[1/2,1],\ t\in[0,1/2]\\
\sigma_0\circ G_{2t-1}\circ H_1\circ\sigma_0^{-1} & z\in[0,1/2],\ t\in[1/2,1]\\
\sigma_1\circ G'_{2t-1}\circ H'_1\circ\sigma_1^{-1} & z\in[1/2,1],\ t\in[1/2,1]
\end{cases}\\
&=\big((H*H')\cdot(G*G')\big)_t
\end{aligned}
\]

        \item For every object $\eta$, a functor 
        \[\mathbf{1}\to \tang_1(\eta,\eta)\]
        picking out the product tangle and identity isotopy. The identity tangle for each object is the tangle of straight vertical lines, parameterized as a standard strand $(\frac{i}{n+1},\frac{1}{2},t), t\in I$, for each $\eta_i\in \eta$. 

        \item For every triple of $T,P,Q$ of composable 1-morphisms an associator
        \[a_{TPQ}:T(PQ)\Rightarrow (TP)Q\]
        that is an invertible 2-morphism.
            Given three tangles $T, P, Q$, there are two ways to compose them, namely $T(PQ)$ and $(TP)Q$, determined by the subdivision of the unit $z$-axis after rescaling. This subdivision into three segments $0<z_1<z_2<1$ is determined by a point in an open 2-simplex, that is, a contractible space. An isotopy between $T(PQ)$ and $(TP)Q$ is a path in this simplex. Hence, up to higher isotopy, there is a unique choice of isotopy, the associator for each triple $T,P,Q$.

        \item For every tangle $T:\eta\to \ve$, invertible 2-morphisms:
        the left and right unitors. The unitors
        \[ \ell_T:T \id_\epsilon \Rightarrow T \quad r_T:\id_\eta T\Rightarrow T \]
        are the unique isotopies that rescale the subdivision of the $z$-axis from
        $[0,\frac{1}{2}]\cup[\frac{1}{2},1]$ to $[0,1-\epsilon]\cup[1-\epsilon,1]$ for $\ell_T$ and from $[0,\frac{1}{2}]\cup[\frac{1}{2},1]$ to $[0,\epsilon]\cup [\epsilon,1]$ for $r_T$. 
        

        \item 
            The coherency conditions for the bicategory $\tang_1$ follow easily from the contractibility of the space of $z$-axis subdivisions. 
        \begin{itemize}
            \item \bf{Pentagon Identity} Let $T,P,Q,R$ be tangles. The pentagon identity is the requirement that the diagram
                \[\begin{tikzcd}
                    & {T(P(QR)} && {T((PQ)R)} \\
                    {(TP)(QR)} &&&& {(T(PQ))R} \\
                    && {((TP)Q)R}
                    \arrow["{1_T\ast a}", from=1-2, to=1-4]
                    \arrow["a"', from=1-2, to=2-1]
                    \arrow["a", from=1-4, to=2-5]
                    \arrow["a"', from=2-1, to=3-3]
                    \arrow["{a\ast 1_R}", from=2-5, to=3-3]
                    \end{tikzcd}\]
            commutes.\\
            Here, the associators are paths in the 3-simplex of 4-component subdivisions of the $z$-axis. Any composition of such paths are again a path in this 3-simplex. As paths are invertible, the pentagon diagram determines a loop. Since the open 3-simplex is contractible this loop can be filled in giving the necessary higher isotopy, and thus equality of these composed 2-morphisms.

            \item \bf{Triangle Identity} For tangles $T,P$, that the diagram
            \[\begin{tikzcd}
        	{T(IP)} \\
        	{(TI)P} & TP
        	\arrow["a"', from=1-1, to=2-1]
        	\arrow["{1\ast r_P}", from=1-1, to=2-2]
        	\arrow["{\ell_T\ast 1}"', from=2-1, to=2-2]
            \end{tikzcd}\]
                commutes follows by an argument analogous to the one for the pentagon diagram.
        \end{itemize}
       \end{itemize} 

\subsection{The concordance bicategory: $\conc_1$}\label{sect:conc1}
    Rather than consider a bicategory with isotopies as 2-morphisms we weaken this to concordances, and define the concordance bicategory.
    
    The concordance bicategory $\conc_1$ is the bicategory consisting of the same 0 and 1-morphisms as $\tang_1$ but with (isotopy classes of) concordances as the 2-morphisms. That is, for every pair of objects $\eta,\ve$, the hom-category is $\conc_1(\eta,\ve)$ consisting of the same objects as those in $\tang_1(\eta,\ve)$, namely tangles but whose morphisms are concordances between tangles. 
    
    More precisely, let $T,P:\eta\to \ve$ be tangles. A morphism between them $\Sigma:T\Rightarrow P$ is an embedding of a 2-manifold with corners $M\times I$ in the 4-cube
            \[\Sigma: M\times I \hookrightarrow I^3\times I\]
            such that the boundary is 
            \[(-T\times \{0\})\cup (P\times \{1\})\cup (-\eta\times \{0\}\times I)\cup(\ve \times \{1\}\times I) \]
            and $\Sigma$ is a (trivial) product in a neighborhood of $t =0,1$ and $z=0,1$.
            Note $M\x I$ is diffeomorphic to a disjoint union of cylinders $S^1\times I$ and squares $I\times I$.
             The identity concordance for a tangle $T$ is just the trivial product embedding of the cylinder $M\times I$ in the 4-cube. These embeddings are then considered up to isotopy relative the boundary.


            Vertical composition of 2-morphisms 
                \[\begin{tikzcd}
                	\eta && \ve
                	\arrow[""{name=0, anchor=center, inner sep=0}, "P"{description, pos=0.3}, from=1-1, to=1-3]
                	\arrow[""{name=1, anchor=center, inner sep=0}, "Q"{description, pos=0.3}, curve={height=24pt}, from=1-1, to=1-3]
                	\arrow[""{name=2, anchor=center, inner sep=0}, "T"{description, pos=0.3}, curve={height=-24pt}, from=1-1, to=1-3]
                	\arrow["\Sigma", between={0.2}{0.8}, Rightarrow, from=2, to=0]
                	\arrow["\Lambda", between={0.2}{0.8}, Rightarrow, from=0, to=1]
                \end{tikzcd}\]
            is by gluing concordances in the $t$ direction. This happens by gluing the 4-cube containing $\Sigma$ to the 4-cube containing $\Lambda$ along the 3-cube containing the common tangle $P$, and then scaling down by factor of 2. After identification and scaling the result is a smoothly embedded submanifold of the 4-cube, the isotopy class of which is denoted $\Sigma\cdot\Lambda$.
            
            If $\Sigma'$ is isotopic to $\Sigma$ and $\Lambda'$ isotopic to $\Lambda$ then by gluing isotopies $\Sigma\to \Sigma'$ and $\Lambda\to \Lambda'$ we get an isotopy $\Sigma\cdot\Lambda\to \Sigma'\cdot\Lambda'$. That is, vertical composition is well-defined on isotopy classes. Given a third concordance $\Gamma:Q\Rightarrow R$, the associativity isotopy
            \[(\Sigma\cdot\Lambda)\cdot\Gamma\cong \Sigma\cdot(\Lambda\cdot\Gamma)\]
            is determined by a rescaling the $t$-axis of $I^4$, that is a diffeomorphism of $[0,1]$. Finally, gluing the identity cylinder to any concordance is isotopic to doing nothing, again from a rescaling of the $t$-axis. This gives well-defined vertical composition of 2-morphisms. 

             Horizontal composition 
            \[\begin{tikzcd}
            	\eta && \ve && \vt
            	\arrow[""{name=0, anchor=center, inner sep=0}, "P"{description}, curve={height=18pt}, from=1-1, to=1-3]
            	\arrow[""{name=1, anchor=center, inner sep=0}, "T"{description}, curve={height=-18pt}, from=1-1, to=1-3]
            	\arrow[""{name=2, anchor=center, inner sep=0}, "{T'}"{description}, curve={height=-18pt}, from=1-3, to=1-5]
            	\arrow[""{name=3, anchor=center, inner sep=0}, "{P'}"{description}, curve={height=18pt}, from=1-3, to=1-5]
            	\arrow["\Sigma", between={0.2}{0.8}, Rightarrow, from=1, to=0]
            	\arrow["{\Sigma '}", between={0.2}{0.8}, Rightarrow, from=2, to=3]
            \end{tikzcd}\]
            is by gluing concordances in the $z$-direction. This is obtained by gluing the 4-cube containing $\Sigma$ and the 4-cube containing $\Sigma'$ together along the 3-cube containing the common boundary $\ve\times I$, then scaling down by 2. The 2-morphism corresponding to horizontal composition is $\Sigma\ast \Sigma'$.

            The interchange law  
            \[(\Sigma\ast \Sigma')\cdot(\Lambda\ast\Lambda')=(\Sigma\cdot\Lambda)\ast (\Sigma'\cdot\Lambda')\]
            is determined by a rescaling  the $zt$-plane, i.e., a diffeomorphism of $[0,1]^2$, fixing the boundary.
            
    \subsubsection{Coherence conditions in $\conc_1$}
    The bicategory coherence conditions in $\conc_1$ follow easily from $\tang_1$ using the  trace concordance of the corresponding isotopy.  Indeed, since $\conc_1$ and $\tang_1$ share the same objects and 1-morphisms, the associators and unitors in $\conc_1$ are simply $\tr(a_{TPQ})$, $\tr(\ell_T)$, and $\tr(r_t)$. It is straightforward to verify that $\tr$ is actually functorial, hence the coherence diagrams carry over to $\conc_1$.
    
Summarizing, we have the following.

\begin{prop}
The bicategory $\conc_1$ is well-defined.  Moreover, the trace concordance construction extends to a 2-functor
\[
\tr \colon \tang_1 \to \conc_1
\]
which is the identity on objects and 1-morphisms.
\end{prop}

\subsection{Another concordance bicategory: $\conc_1^{c_0}$}\label{sect:zero}

Rather than considering concordances up to isotopy we can weaken this and consider concordances up to higher concordance to obtain a bicategory $\conc_1^{c}$. A general concordance between surfaces was shown to be quite boring,\cite{BSMF_1965__93__225_0},\cite{sunukjian2013surfaces4manifoldsconcordanceisotopy}. In order to overcome this, the notion of 0-concordance of knotted 2-spheres was introduced by Melvin \cite{melvin1977blowing} and generalized to knotted surfaces of genus $g$ \cite{sunukjian2013surfaces4manifoldsconcordanceisotopy}. 

\begin{defn}
    Let $K,K': \Sigma_g\hr \R^4$ be embeddings of a genus $g\geq 0$ surface. A \emph{0-concordance} between $K$ and $K'$ is a embedding $C:\Sigma_g
    \x I\hr \R^4\x I$ such that
    \[C|_{\Sigma_g\x\{0\}}=K\text{ and }C|_{\Sigma_g\x \{1\}}=K'\]
    and every regular level set $(\Sigma_g\x I)\cap (\R^4\x\{t\})$ consists of a $\Sigma_g$ and a disjoint union of $S^2$'s.
\end{defn}

We extend this definition to 0-concordance between manifolds with corners.

\begin{defn}
    Let $T,P: M\hookrightarrow I^3$ be tangles with underlying manifold $M\cong [0,1]^{\sqcup n}\sqcup (S^1)^{\sqcup m}$. Let $\Sigma, \Sigma':M\times I\hookrightarrow I^4$ be two concordances between $T$ and $P$. A \emph{0-concordance} between $\Sigma$ and $\Sigma'$ is an embedding
    \[C:(M\times I)\times I \hookrightarrow I^5 \quad \text{ such that }\]
    \[ C|_{(M\times I)\times \{0\}}=\Sigma \quad \quad
 C|_{(M\times I)\times \{1\}}=\Sigma' \quad \text{ and }\]
    \[C|_{(M\times \{0\})\times I}=T\times I \quad \quad
    C|_{(M\times \{1\})\times I}=P\times I.\]
    We further require that every regular level set $(M\times I)\times I\cap (I^4\times \{t\})$ is a concordance between $T$ and $P$ along with a disjoint union of $S^2$'s.
    \end{defn}

\begin{rmk}
     As the boundaries of $\Sigma$ and $\Sigma'$ are the same, the topology changes that happen along the concordance $C$ are all disjoint from $\partial \Sigma\times I=\partial \Sigma'\times I$. The notion of 0-concordance then is restricting the possible topology changes to birth and deaths of spheres or their merging/splitting.
     Moreover, the trace of an isotopy gives a 0-concordance whose regular level sets contain no $S^2$'s at all. 
\end{rmk}

With this notion of 0-concordance we can define another concordance bicategory.

\begin{defn}
    The bicategory $\conc_1^{c_0}$ has the same 0 and 1 morphisms as $\conc_1$, but the 2-morphisms are concordances modulo 0-concordance rather than isotopy.
\end{defn}

Vertical and horizontal composition of 2-morphisms works the same as in $\conc_1$, gluing along common 3-cubes. All associators, unitors, and coherence data carry over from $\conc_1$, as isotopy of surfaces implies 0-concordance of surfaces.

We can  define the quotient functor
\[q:\conc_1\to \conc_1^{c_0}\]
that acts as identity on 0 and 1-morphisms and sends each isotopy class of concordances to its equivalence class under  0-concordance. 

\begin{prop}
    The quotient functor $q:\conc_1\to \conc_1^{c_0}$ is well-defined.
\end{prop}

\begin{pf}
    Let $\Sigma$ be a concordance. Let $[\Sigma]_I$ and $[\Sigma]_{c_0}$ denote the isotopy class and the 0-concordance class of $\Sigma$, respectively. As with the trace functor we just need to see that vertical composition and identities are well defined. In each bicategory we have $[\Sigma]_j[\Sigma']_j:=[\Sigma\Sigma']_j$, for $j={c_0}, I$. Then 
    \[q([\Sigma]_I)\cdot q([\Sigma']_I):=q([\Sigma\cdot \Sigma']_I):=[\Sigma\cdot\Sigma']_{c_0}:=[\Sigma]_{c_0}\cdot[\Sigma']_{c_0}\]
    \[q([\id_T]_I)=[\id_T]_{c_0}=:\id_T=\id_{q(T)}\]
    Once again the necessary 2-cells 
   \[
   \forall\,\eta\in\mathrm{Ob}_{\mathsf{Conc}_1}\qquad
   \mathrm{Id}_{q(\eta)}\xRightarrow{\phi_\eta}q(\mathrm{Id}_\eta)
   \]
   \[
   \forall\,(T,T’)\in\mathsf{Conc}_1(\eta,\varepsilon)\times\mathsf{Conc}_1(\varepsilon,\vartheta)
   \qquad q(T)q(T’)\xRightarrow{\phi_{TT’}}q(TT’)
   \]
    are all identities and all coherence conditions follow.
\end{pf}

\subsection{Invertibility of 2-morphisms} \label{inv 2morph}

 In the bicategory $\tang_1$, invertibility of 2-morphisms is simple. As every 2-morphism is an isotopy, they are necessarily invertible from both sides, just compose with the reverse isotopy. 

    In $\conc_1$, invertibility is not  guaranteed as there are many non-invertible concordances; below are a couple examples.

 \begin{ex}
   Here is an explicit example of a concordance with no inverse, one-sided or two-sided that was suggested by Maggie Miller.
   Let $C$ be the usual ribbon concordance from the square knot to the unknot, and let
   $A=C^*C:\mathcal U\to\mathcal U$ be the glued concordance. The fundamental group $G$ of
   the complement of $A$ is the knot group of the trefoil (the braid group with three strands). If $B:\mathcal U\to\mathcal U$
   satisfied $A\cdot B\cong\mathrm{Id}_{\mathcal U}$ or
   $B\cdot A\cong\mathrm{Id}_{\mathcal U}$, then van Kampen’s theorem would give
   $G*_{\mathbb Z}G_B\cong\mathbb Z$, where $G_B$ is the group of the complement of $B$ and
   the amalgamating $\mathbb Z$ is generated by a meridian. This is impossible, since $G$
   embeds in the amalgamated free product.
\end{ex}

 
 As Sumners discusses in \cite{Sumners1971} (Proposition 2.1), given a knot concordance that is invertible from both ends one gets an induced $h$-cobordism between the complements of the two knots, implying that the two knots must be isotopic. Equivalently, if two knots are not isotopic then there can be no concordances between them that are invertible from both ends.

We can also analyze concordances with only a one-sided inverse. These do not induce $h$-cobordisms on the complements and can thus be between non-isotopic knots. Prime examples come from doubly slice knots, 1-knots that arise as the equatorial slice of a trivially knotted 2-sphere in 4-space. These knots are concordant to the unknot but not isotopic to it, e.g., $9_{46}$ knot and any knot of the form $K\#-K$ \cite{Sumners1971}. In these cases the concordance arises as the slice disk of the knot. 

 \begin{rmk}
    The result of Zeeman \cite{zeeman1965twisting} showing that $\pm 1$ twist-spun knots are trivial implies that any knot of the form $K\# -K$ is doubly slice. This shows that there are at least two distinct isotopy classes of concordances from $\UU\to (K\#-K)$, neither of which has a two-sided inverse.
\end{rmk}

Interestingly, when considering concordances up to higher concordance rather than isotopy, that is, the 2-morphisms in $\conc_1^c$, they all become invertible. (This is not the case for 0-concordance, there exist non-invertible knotted spheres, which correspond to knotted annuli \cite{Joseph}.) The case of concordances between links is shown in \cite{MeilhanYasuhara}. What remains to be seen is that a a 2-morphism between general tangles $T\Rightarrow T'$ is invertible up to higher concordance. Indeed, the construction of such a concordance is the same.
Let $\Sigma$ be a concordance from the tangle $T$ to tangle $P$ and $\overline{\Sigma}$ the same geometric concordance but going from $P$ to $T$. Consider the 3-manifold $\Sigma\times I$. Identify $P\times I\sim P\x \{0\}$. The result is a 3-manifold with corners whose relevant boundary is $T\x I$ and $\Sigma\cdot\overline{\Sigma}$. Similarly, we can identify $T\x I\sim T \times \{0\}$ to get a higher concordance between $P\x I$ and $\overline{\Sigma}\cdot\Sigma$.

\section{The framed concordance bicategory: $\conc_1^\nu$}\label{sect:framed}

  Let us fix some conventions for normal framings, moving forward just called framings.
Note this is all with respect to the standard metric on $I^3\subset \R^3$.

\begin{defn}\label{def:ft}
Let $M$ be a compact 1-manifold. A \emph{framed tangle} is an orientation-preserving embedding $\underline{\nu}_T \colon M\times D^2\hookrightarrow I^3$ whose restriction $T=\underline{\nu}_T|_{M\times0}$ is a tangle, and which is standard near $I^2\times\{0,1\}$. 

\end{defn}

\emph{Standard} means that the fiber over an endpoint is the round disk of radius $r_n$ in the horizontal plane, framed by $(e_1,\,t\times e_1)$, where $t=\pm e_3$ is the oriented tangent, and
   $r_n:=\tfrac{1}{4(n+1)}$ for $n$ boundary points, so that the disks are disjoint and lie in the interior of $I^2$.

The frame $(e_1,t\times e_1)$ is $(e_1,e_2)$ at upward ends and $(e_1,-e_2)$ at downward ends.

\begin{defn}\label{def:fn}
For a closed component $K$ of a framed tangle, $\fr(K,\underline{\nu}_K):=\mathrm{lk}\bigl(K,\underline{\nu}_K(\ell(V))\bigr)\in\Z$. 
\end{defn}

This is the framing measured against the Seifert framing. It is an isotopy invariant, and it classifies framings of $K$ up to isotopy of the framing.

\begin{defn}\label{def:fc}
A \emph{framed concordance} $(T_0,\underline{\nu}_{T_0})\Rightarrow(T_1,\underline{\nu}_{T_1})$ is an orientation-preserving embedding
\[
\underline{\nu}_\Sigma \colon M\times D^2\times I\hookrightarrow I^3\times I
\]
that restricts to $\underline{\nu}_{T_i}$ over $t=i$, is a product near $t=0,1$, and is standard along the sides. Two framed concordances are identified if they are isotopic rel boundary through such embeddings.
\end{defn}

\begin{defn}\label{def:bicat}
$\tang_1^\nu$ and $\conc_1^\nu$ have the objects of $\tang_1$ and framed tangles as 1-morphisms. The 2-morphisms of $\tang_1^\nu$ are homotopy classes rel endpoints of paths of framed tangles. Those of $\conc_1^\nu$ are framed concordances as in Definition \ref{def:fc}. Compositions are given by stacking in $t$ and in $z$.
\end{defn}

Associators and unitors in  $\tang_1^{\nu}$ (and hence by applying trace, in $\conc_1^\nu$) are given by the same subdivisions and rescaling as in the unframed case, which continue to be unique up to higher (framed) isotopy.  Similarly, the coherence conditions are given by the same rescaling/reparametrizations as before.  That is, we have proven the following.

\begin{prop}
The bicategories $\tang^\nu_1$ and $\conc^\nu_1$ are well-defined.  Moreover, the (framed) trace concordance construction extends to a 2-functor
\[
\tr \colon \tang^\nu_1 \to \conc^\nu_1
\]
which is the identity on objects and 1-morphisms.
\end{prop}

\section{Top level categories: recovering the concordance group}\label{sect:group}

In the classical 1-category of tangles, where objects are sequences and morphisms are isotopy classes of tangles, the hom-set $\text{Hom}(\emptyset,\emptyset)$ is all tangles that have no boundary, in other words, $\text{Hom}(\emptyset,\emptyset)$ is the set of isotopy classes of links. In the bicategory case we have not just a hom-set but a hom-category whose objects are links, and morphisms are either isotopies, in the case of $\tang_1$ or concordances in the case of $\conc_1$.

In the tangle bicategory we have $\tang_1(\emptyset,\emptyset)=:\link_I$, links with (isotopy classes of) isotopies as morphisms. The category $\link_I$ is in fact a groupoid as all isotopies have two sided inverses. Additionally, for any $m\geq 1$ there is a full subcategory $\link_I^m\subset \link_I$ whose objects are links with only $m$ connected components. In the case of 1-component links we will use the notation $\knot_I:=\link_I^1$. Moreover, these subcategories are all disjoint from each other as there are no isotopies between links with $n$ components and links with $m$ components for $n\neq m$.

The set of isomorphism classes of objects in $\link_I$ (which is equal to set of path components since $\link_I$ is a groupoid) recovers $\{\text{Links}\}/_{\text{isotopy}}$, the set of isotopy classes of smooth links.  In this way $\link_I$ is a categorification of the set of links modulo isotopy. Focusing on $\knot_I$ each connected component is a collection of knots and isotopies between them.

In the concordance case the hom-category  $\conc_1(\emptyset,\emptyset)=:\link_c$ consists of links with concordances between them, considered up to isotopy. As with $\link_I$, we can restrict to the subcategories $\link_c^m\subset \link_c$ containing only $m$ component links, all of which are again disjoint from each other. In particular we denote $\knot_c:=\link_c^1$.

In contrast to $\link_I$, the category $\link_c$ contains non-invertible concordances, including concordances with only one-sided inverses, and is therefore far from being a groupoid.
The upshot is that $\link_c$ encodes both isotopy classes of links and concordance classes as we see below. The same holds true for $\knot_c$.

It follows from Section \ref{inv 2morph}, that isomorphism in $\knot_c$ encodes isotopy.

\begin{prop}
    The set of isomorphism classes of objects in $\knot_c$ recovers the set of isotopy classes of knots in $I^3$. That is,
    \[Obj(\knot_c)/_{\text{isomorphism}}\, \cong \{\text{knots in $I^3$}\}/_{\text{isotopy}} \]
\end{prop}

It is also straightforward to check that concordance is encoded by path components.

\begin{thm}
    The set $\pi_0(\knot_c)$ of connected components of the category $\knot_c:=\conc_1(\es,\es)^1$ is the set of concordance classes of knots in $I^3$. Moreover, knot connect sum $\#$ defines a group operation on $\pi_0(\knot_c)$ and the set theoretic identity map gives a group isomorphism to the smooth concordance group
    \[(\pi_0(\knot_c),\#)\cong (\CC,\#)\]
\end{thm}

\begin{proof}
    By definition, the existence of a morphism between two knots in $\knot_c$ is the same as the existence a concordance between said knots, hence as sets
    \[\CC\cong Obj(\knot_c)/_{\sim}\]
    where $\sim$ is the equivalence relation generated by the existence of a morphism between two objects. In fact this equivalence relation is precisely, the one defining $\pi_0(\knot_c)$. Therefore, as sets
    \[\CC\cong Obj(\knot_c)/\sim \cong \pi_0(\knot_c)\]
    Fox and Milnor \cite{FoxMilnor} showed that knot connect sum is a well-defined group operation on knot concordance classes $\CC$. Hence, it also is defined on $\pi_0(\knot_c)$.
\end{proof}

We can say much less about higher homotopy groups, e.g.,  $\pi_1(\mathsf{Knot_c},K)$, as $\knot_c$ is not a groupoid and hence its nerve needs to be fibrantly replaced.  The resulting simplicial set is sufficiently complicated, making computations difficult.  
 One might hope that $\mathsf{Knot_c}$ admits a homotopy calculus of fractions \cite{DK80}, which simplifies computations of higher homotopy groups, but we have been unable to prove this.  Getting some handle on $\pi_1 (\mathsf{Knot_c},K)$ and comparing it to $\pi_1 (\mathrm{Emb}(S^1,\R^3),K)$, for instance using the work of Budney \cite{Bud10}, seems like a valuable endeavor.

\section{Categorifying the satellite action}

Let us consider the top hom-category in the framed case,
$\mathsf{Knot}^\nu_c := \mathsf{Conc}^\nu_1(\emptyset,\emptyset)^1$.
Write $V := S^1\times D^2$. An object $(K,\underline{\nu}_K)$ is a knot with a
trivialized tubular neighborhood, that is, an orientation-preserving embedding
\[
\underline{\nu}_K : V \hookrightarrow I^3, \qquad
\underline{\nu}_K(\theta,0)=K(\theta).
\]
Its \emph{framing number} is
$\mathrm{lk}\big(K,\underline{\nu}_K(S^1\times\{1\})\big)\in\mathbb{Z}$.

A morphism $(K,\underline{\nu}_K)\to(J,\underline{\nu}_J)$ is a framed
concordance $(\Sigma,\underline{\nu}_\Sigma)$, that is, an orientation-preserving
embedding
\[
\underline{\nu}_\Sigma : V\times I \hookrightarrow I^3\times I
\]
that restricts to $\underline{\nu}_K$ and $\underline{\nu}_J$ over $t=0$ and
$t=1$ and is a product near both ends, taken up to isotopy rel boundary through
such embeddings. Here $\Sigma=\underline{\nu}_\Sigma|_{S^1\times\{0\}\times I}$
is the underlying concordance. Composition is by stacking in the $t$-direction,
and the identity of $(K,\underline{\nu}_K)$ is $\underline{\nu}_K\times\mathrm{id}_I$.
We often write $\Sigma$ for $(\Sigma,\underline{\nu}_\Sigma)$, but the
neighborhood is part of the data. Given framings of $K$ and $J$, a framing of
$\Sigma$ extending them exists if and only if the framing numbers agree. When it
exists it is not unique: up to homotopy rel boundary, the extensions form a
torsor over $H^1(S^1\times I,S^1\times\partial I;\mathbb{Z})\cong\mathbb{Z}$.

Consequently, two framed knots are framed concordant if and only if the underlying
knots are concordant and their framing numbers agree. Framing numbers add under
connected sum, so framed concordance classes form a group isomorphic to
$\mathcal{C}\oplus\mathbb{Z}$ (compare \cite{Cha_2010}, where the analogous statement
is shown for knots in homology spheres). As in the unframed case,
$\pi_0(\mathsf{Knot}^\nu_c)$ is the set of framed concordance classes of knots,
and the isomorphism classes of objects are the isotopy classes of framed knots.

We will now lift the satellite construction to a categorical action on
$\mathsf{Knot}^\nu_c$. At the level of objects, the framed satellite operation
and the resulting monoid action on framed knots appear in \cite{FNOP}.

\subsection{The satellite pattern category}

\begin{defn}
A \emph{framed pattern} $(P,\underline{\nu}_P)$ is an orientation-preserving
embedding $\underline{\nu}_P : V\hookrightarrow V$. Its underlying pattern is
$P=\underline{\nu}_P|_{S^1\times\{0\}} : S^1\hookrightarrow V$.
\end{defn}

Recall, that if $P$ has winding number $w$, its \emph{framing number} is the integer $n$ with
\[
[\underline{\nu}_P(S^1\times\{1\})] = w\,[S^1\times\{1\}] + n\,\mu_P
\in H_1(V\setminus P;\mathbb{Z}),
\]
where $\mu_P$ is the meridian of $P$.

\begin{prop}
There is a groupoid $\mathsf{Satl}^\nu$ whose objects are framed patterns and
whose morphisms $(P,\underline{\nu}_P)\to(P',\underline{\nu}_{P'})$ are smooth
paths $\hat H_t : V\hookrightarrow V$, $t\in I$, of orientation-preserving
embeddings from $\underline{\nu}_P$ to $\underline{\nu}_{P'}$, constant near
$t=0,1$ and taken up to homotopy rel endpoints. Composition $\hat H\cdot\hat H'$
is concatenation, read left to right, and identities are constant paths.
\end{prop}

We write $H_t=\hat H_t|_{S^1\times\{0\}}$ for the underlying isotopy of patterns.
As with concordances, $\hat H$ is part of the data and is not determined by $H$.

\begin{proof}
As before, reparametrizing time gives homotopies rel endpoints that show associativity and
the unit laws. The inverse of $\hat H_t$ is $\hat H_{1-t}$.
\end{proof}

\begin{lem}
The groupoid $\mathsf{Satl}^\nu$ is strict monoidal, with product
\[
\underline{\nu}_{P\star Q} = \underline{\nu}_Q\circ\underline{\nu}_P,
\qquad
(\hat H\star\hat G)_t = \hat G_t\circ\hat H_t,
\]
and unit $\mathcal{U}$ the core of $V$ with $\underline{\nu}_{\mathcal{U}}=\mathrm{id}_V$.
\end{lem}

\begin{proof}
The underlying pattern of $P\star Q$ is $\underline{\nu}_Q\circ P$, the satellite
of $Q$ with pattern $P$. If $\hat H$ runs from $\underline{\nu}_P$ to
$\underline{\nu}_{P'}$ and $\hat G$ from $\underline{\nu}_Q$ to
$\underline{\nu}_{Q'}$, then $\hat G_t\circ\hat H_t$ runs from
$\underline{\nu}_{P\star Q}$ to $\underline{\nu}_{P'\star Q'}$, and its class
depends only on the classes of $\hat H$ and $\hat G$. Evaluating at each $t$ gives
\[
(\hat H\cdot\hat H')\star(\hat G\cdot\hat G')
=(\hat H\star\hat G)\cdot(\hat H'\star\hat G'),
\]
so $\star$ is a functor. Composition of embeddings is strictly associative with
unit $\mathrm{id}_V$. Hence the associator and unitors are identities and the
coherence conditions hold.
\end{proof}

\begin{rmk}
The monoidal category $\mathsf{Satl}^\nu$ does not admit a braiding. Let $P$ be
an unknot contained in a ball in $V$, and let $Q$ be the connected sum of the
core of $V$ with a trefoil. Then $P\star Q$ is an unknot contained in a ball,
while $Q\star P$ is a trefoil contained in a ball. These are not isotopic in $V$,
so $P\star Q\not\cong Q\star P$.
\end{rmk}

\subsection{The categorified satellite action}\label{sect:satellite}

\begin{defn}\label{def:satellite-knot}
Let $(P,\underline{\nu}_P)$ be an object of $\mathsf{Satl}^\nu$ and
$(K,\underline{\nu}_K)$ an object of $\mathsf{Knot}^\nu_c$. The \emph{satellite knot}
$(PK,\underline{\nu}_{PK})$ is the object of $\mathsf{Knot}^\nu_c$ given by
\[
\underline{\nu}_{PK} := \underline{\nu}_K\circ\underline{\nu}_P :
V \hookrightarrow V \hookrightarrow I^3 .
\]
Its underlying knot is $PK=\underline{\nu}_K\circ P$.
\end{defn}

Note, that now, as opposed to our conventions of Section 2, $PK$ depends on the framing datum, i.e., it doesn't just assume the 0-framing.

It is well known that satellite operations are well defined on concordance classes of
knots. That is, if $K$ and $J$ are concordant, then so are the satellites $PK$ and $PJ$,
via an induced concordance. A framing of the concordance between $K$ and $J$ determines
the induced concordance, as follows.

\begin{defn}\label{def:induced-concordance}
Let $(\Sigma,\underline{\nu}_\Sigma):(K,\underline{\nu}_K)\to(J,\underline{\nu}_J)$ be a
morphism in $\mathsf{Knot}^\nu_c$ and let $(P,\underline{\nu}_P)\in\mathsf{Satl}^\nu$. The
\emph{induced concordance} $(P\Sigma,\underline{\nu}_{P\Sigma})$ is given by
\[
\underline{\nu}_{P\Sigma} := \underline{\nu}_\Sigma\circ(\underline{\nu}_P\times\mathrm{id}_I) :
V\times I \hookrightarrow V\times I \hookrightarrow I^3\times I .
\]
\end{defn}

The underlying concordance is $P\Sigma=\underline{\nu}_\Sigma\circ(P\times\mathrm{id}_I)$,
the satellite of $\Sigma$ by the identity cylinder of $P$; it depends on
$\underline{\nu}_\Sigma$.

\begin{lem}\label{lem:FP}
Every object $(P,\underline{\nu}_P)\in\mathsf{Satl}^\nu$ determines a functor
\[
F_P : \mathsf{Knot}^\nu_c \to \mathsf{Knot}^\nu_c, \qquad
(K,\underline{\nu}_K)\mapsto(PK,\underline{\nu}_{PK}), \qquad
(\Sigma,\underline{\nu}_\Sigma)\mapsto(P\Sigma,\underline{\nu}_{P\Sigma}).
\]
\end{lem}

\begin{proof}
Precomposition with $\underline{\nu}_P\times\mathrm{id}_I$ takes isotopies rel boundary to
isotopies rel boundary, so $F_P$ is well defined on morphisms. It takes the identity
$\underline{\nu}_K\times\mathrm{id}_I$ to
$(\underline{\nu}_K\circ\underline{\nu}_P)\times\mathrm{id}_I$, which is the identity of
$PK$. Since $\underline{\nu}_P\times\mathrm{id}_I$ preserves the $t$-coordinate,
precomposition commutes with stacking, so $P(\Sigma\cdot\Lambda)=P\Sigma\cdot P\Lambda$.
\end{proof}

\begin{lem}\label{lem:etaH}
Every morphism $\hat H:(P,\underline{\nu}_P)\to(P',\underline{\nu}_{P'})$ in
$\mathsf{Satl}^\nu$ determines a natural transformation $\eta^H:F_P\Rightarrow F_{P'}$
whose component at $(K,\underline{\nu}_K)$ is the framed concordance
\[
\eta^H_K : V\times I \hookrightarrow I^3\times I, \qquad
\eta^H_K(v,t)=\big(\underline{\nu}_K(\hat H_t(v)),\,t\big).
\]
Moreover $\eta^{H\cdot H'}=\eta^H\cdot\eta^{H'}$, and $\eta^H$ is the identity when
$\hat H$ is constant.
\end{lem}

In words, $\eta^H_K$ is the identity cylinder on $K$ satellited by the trace of $\hat H$.

\begin{proof}
A homotopy of $\hat H$ rel endpoints gives an isotopy of $\eta^H_K$ rel boundary, so
$\eta^H_K$ is well defined. The last two claims are immediate from the formula.

For naturality, let $\Sigma:K\to J$ be a morphism in $\mathsf{Knot}^\nu_c$. We must show
that the square
\[
\begin{tikzcd}
PK \arrow[r,"\eta^H_K"] \arrow[d,"P\Sigma"'] & P'K \arrow[d,"P'\Sigma"] \\
PJ \arrow[r,"\eta^H_J"'] & P'J
\end{tikzcd}
\]
commutes. Let $\widetilde\Sigma=\mathrm{Id}_K\cdot\Sigma\cdot\mathrm{Id}_J$, with the
$t$-direction parametrized by $u\in[0,3]$ so that $\Sigma$ lies over $[1,2]$. For a smooth
function $s:[0,3]\to[0,1]$ that is $0$ near $0$ and $1$ near $3$, define
\[
\Theta_s : V\times[0,3]\hookrightarrow I^3\times[0,3], \qquad
\Theta_s(v,u)=\underline{\nu}_{\widetilde\Sigma}\big(\hat H_{s(u)}(v),\,u\big).
\]
This is the level-preserving embedding $(v,u)\mapsto(\hat H_{s(u)}(v),u)$ of $V\times[0,3]$
into itself, followed by $\underline{\nu}_{\widetilde\Sigma}$. It is therefore a framed
concordance from $PK$ to $P'J$. The set of such functions $s$ is convex, so any two of the
$\Theta_s$ are isotopic rel boundary.

If $s$ increases only on $[0,1]$, then
$\Theta_s=\eta^H_K\cdot P'\Sigma\cdot\mathrm{Id}_{P'J}$. If $s$ increases only on $[2,3]$,
then $\Theta_s=\mathrm{Id}_{PK}\cdot P\Sigma\cdot\eta^H_J$. Hence
$\eta^H_K\cdot P'\Sigma=P\Sigma\cdot\eta^H_J$ in $\mathsf{Knot}^\nu_c$.
\end{proof}

\begin{defn}\label{def:End}
The category $\mathsf{End}(\mathsf{Knot}^\nu_c)$ has endofunctors as objects and natural
transformations as morphisms. It is a strict monoidal category under composition of
functors, $(F,G)\mapsto F\circ G$, and horizontal composition of natural transformations,
with unit the identity functor $1$.
\end{defn}

\begin{thm}\label{thm:monoidal-functor}
The assignments $(P,\underline{\nu}_P)\mapsto F_P$ and $\hat H\mapsto\eta^H$ define a
strict monoidal functor
\[
\mathsf{Satl}^\nu \to \mathsf{End}(\mathsf{Knot}^\nu_c).
\]
\end{thm}

\begin{proof}
Functoriality is Lemma~\ref{lem:etaH}. On objects we have
\[
\underline{\nu}_{P(QK)}
=\underline{\nu}_{QK}\circ\underline{\nu}_P
=\underline{\nu}_K\circ\underline{\nu}_Q\circ\underline{\nu}_P
=\underline{\nu}_K\circ\underline{\nu}_{P\star Q}
=\underline{\nu}_{(P\star Q)K},
\]
and the same computation with $\underline{\nu}_\Sigma$ in place of $\underline{\nu}_K$ and
$\underline{\nu}_P\times\mathrm{id}_I$, $\underline{\nu}_Q\times\mathrm{id}_I$ in place of
$\underline{\nu}_P$, $\underline{\nu}_Q$ applies to morphisms. Hence
$F_P\circ F_Q=F_{P\star Q}$. Since $\underline{\nu}_{\mathcal U}=\mathrm{id}_V$, also
$F_{\mathcal U}=1$. We may therefore take the coherence maps
$\mu^{P,Q}:F_P\circ F_Q\Rightarrow F_{P\star Q}$ and $\phi:1\Rightarrow F_{\mathcal U}$ to
be identities, and the associativity and unit conditions hold.

It remains to check that $\mu^{P,Q}$ is natural in $P$ and $Q$. For morphisms
$\hat H:P\to P'$ and $\hat G:Q\to Q'$, the horizontal composite of $\eta^H$ and $\eta^G$
has component $P(\eta^G_K)\cdot\eta^H_{Q'K}$ at $K$, so we must show that
\begin{equation}\label{eq:mu-natural}
\eta^{H\star G}_K = P(\eta^G_K)\cdot\eta^H_{Q'K}.
\end{equation}
Let $(a,b):I\to[0,1]^2$ be a smooth path from $(0,0)$ to $(1,1)$ that is constant near its
endpoints, and consider the framed concordance
\[
V\times I\hookrightarrow I^3\times I, \qquad
(v,u)\mapsto\big(\underline{\nu}_K\circ\hat G_{a(u)}\circ\hat H_{b(u)}(v),\,u\big).
\]
When $a=b$, this is $\eta^{H\star G}_K$ up to reparametrizing $u$. When $a$ increases from
$0$ to $1$ first and then $b$ does, it is $P(\eta^G_K)\cdot\eta^H_{Q'K}$. The space of such
paths is convex, so the two are isotopic rel boundary, which proves \eqref{eq:mu-natural}.
\end{proof}

We now describe the effect of this functor on $\pi_0$. For $s\in\mathbb{Z}$ let
\[
\tau_s:V\to V, \qquad \tau_s(\theta,z)=(\theta,e^{2\pi i s\theta}z), \qquad
\theta\in S^1=\mathbb{R}/\mathbb{Z},
\]
be the map that inserts $s$ full twists, and for a pattern $P$ write $P_s:=\tau_s(P)$. Let
$w(P)$ denote the winding number of $P$. For a pattern $P$ and an unframed knot $K$, we
write $P(K)$ for the classical satellite, formed with the $0$-framing of $K$. Similarly,
for unframed patterns $P\star Q$ is formed with the $0$-framing of $Q$. Let $\mathcal S$ be
the monoid of isotopy classes of patterns under this product.

\begin{lem}\label{lem:framing-computation}
Let $(P,\underline{\nu}_P)$ be a framed pattern with framing number $n$ and winding number
$w$.
\begin{enumerate}
\item If $(K,\underline{\nu}_K)$ is a framed knot with framing number $m$, then
$\underline{\nu}_K\circ\underline{\nu}_P$ has underlying knot isotopic to $P_m(K)$ and
framing number $n+w^2m$.
\item If $(Q,\underline{\nu}_Q)$ is a framed pattern with framing number $m$, then
$\underline{\nu}_Q\circ\underline{\nu}_P$ has underlying pattern isotopic to $P_m\star Q$
and framing number $n+w^2m$.
\end{enumerate}
\end{lem}

\begin{proof}
Write $\ell=S^1\times\{1\}\subset V$, and recall that
$[\underline{\nu}_P(\ell)]=w[\ell]+n\mu_P$ in $H_1(V\setminus P;\mathbb{Z})$.

(1) Let $\underline{\nu}^0_K$ be a neighborhood of $K$ with framing number $0$. Then
$\underline{\nu}_K$ and $\underline{\nu}^0_K\circ\tau_m$ both have framing number $m$, so
they are isotopic, and the underlying knot is isotopic to
$\underline{\nu}^0_K(\tau_m(P))=P_m(K)$. For the framing number, let
$PK=\underline{\nu}_K(P)$. Applying $\underline{\nu}_K$ to the formula above gives
\[
\mathrm{lk}\big(\underline{\nu}_K\underline{\nu}_P(\ell),PK\big)
= w\,\mathrm{lk}\big(\underline{\nu}_K(\ell),PK\big)+n .
\]
On $\partial\underline{\nu}_K(V)$ the curve $\underline{\nu}_K(\ell)$ is homologous to
$\lambda_K+m\mu_K$, where $\lambda_K$ is the Seifert longitude and $\mu_K$ the meridian.
Since $\lambda_K$ bounds a surface outside $\underline{\nu}_K(V)$, it has linking number
$0$ with $PK$, while $\mathrm{lk}(\mu_K,PK)=w$. The total is $w\cdot wm+n$.

(2) The underlying pattern is identified as in (1). Write $w_Q$ for the winding number of
$Q$ and $R=\underline{\nu}_Q(P)$ for the underlying pattern. In
$H_1(V\setminus R;\mathbb{Z})$ we have
$[\underline{\nu}_Q(\ell)]=w_Q[\ell]+m\mu_Q$ and $\mu_Q=w\,\mu_R$. Therefore
\[
[\underline{\nu}_Q\underline{\nu}_P(\ell)]
= w\big(w_Q[\ell]+mw\,\mu_R\big)+n\mu_R
= ww_Q[\ell]+(n+w^2m)\mu_R. \qedhere
\]
\end{proof}

The factor $w^2$ and the twisted patterns $P_m$ also appear, in the language of Dehn
surgery, in work of Gordon \cite{Gordon}.

\begin{thm}\label{thm:decategorify}
\leavevmode
\begin{enumerate}
\item Framing numbers give bijections
$\pi_0(\mathsf{Knot}^\nu_c)\cong\mathcal C\times\mathbb Z$ and
$\pi_0(\mathsf{Satl}^\nu)\cong\mathcal S\times\mathbb Z$. Under the second bijection, the
product $\star$ induces the monoid structure
\[
([P],n)\star([Q],m)=\big([P_m\star Q],\,n+w(P)^2m\big),
\]
with unit $([\mathcal U],0)$. We denote this monoid by $\mathcal S^\nu$.
\item Taking $\pi_0$ decategorifies the functor of Theorem~\ref{thm:monoidal-functor} to
the monoid action
\[ \mathcal S^\nu \to
\mathsf{Map}(\mathcal C\times\mathbb Z,\mathcal C\times\mathbb Z), \qquad
([P],n)\mapsto\Big[\varphi_{P,n}:([K],m)\mapsto\big([P_m(K)],\,n+w(P)^2m\big)\Big].
\]
\item The subset $\mathcal S\times\{0\}$ is a submonoid isomorphic to $\mathcal S$, and its
action preserves $\mathcal C\times\{0\}$. The resulting action
\[
\mathcal S\to\mathsf{Map}(\mathcal C,\mathcal C), \qquad
[P]\mapsto\big([K]\mapsto[P(K)]\big)
\]
is the classical one described by Davis and Ray \cite{Davis_2016}.
\end{enumerate}
\end{thm}

\begin{proof}
(1) Two framed knots are framed concordant if and only if the underlying knots are
concordant and the framing numbers agree, which gives the first bijection. Since
$\mathsf{Satl}^\nu$ is a groupoid, $\pi_0(\mathsf{Satl}^\nu)$ is its set of isomorphism
classes, that is, of framed patterns up to framed isotopy. An isotopy of patterns extends
to an isotopy of framed neighborhoods and preserves the framing number, and two framed
neighborhoods of the same pattern are isotopic if and only if their framing numbers agree.
This gives the second bijection. The formula for $\star$ is
Lemma~\ref{lem:framing-computation}(2).

(2) An endofunctor $F$ of $\mathsf{Knot}^\nu_c$ induces a map
$\widetilde F:\pi_0(\mathsf{Knot}^\nu_c)\to\pi_0(\mathsf{Knot}^\nu_c)$,
$\widetilde F([K])=[F(K)]$. This satisfies
$\widetilde{F\circ G}=\widetilde F\circ\widetilde G$. If there is a natural transformation
$F\Rightarrow G$, then its components are morphisms $F(K)\to G(K)$, so
$\widetilde F=\widetilde G$. Hence the functor of Theorem~\ref{thm:monoidal-functor}
descends to a monoid homomorphism making the square
\[
\begin{tikzcd}
\mathsf{Satl}^\nu \arrow[r] \arrow[d] &
\mathsf{End}(\mathsf{Knot}^\nu_c) \arrow[d] \\
\mathcal \mathcal S^\nu \arrow[r,dashed] &
\mathsf{Map}(\mathcal C\times\mathbb Z,\mathcal C\times\mathbb Z)
\end{tikzcd}
\]
commute. By Lemma~\ref{lem:framing-computation}(1),
\[
\widetilde F_P([K],m)=[PK,\underline{\nu}_{PK}]
=\big([P_m(K)],\,n+w(P)^2m\big)=\varphi_{P,n}([K],m).
\]

(3) Set $n=m=0$ in (1) and (2), and note that $P_0=P$.
\end{proof}

\begin{rmk}
Although $\mathcal S^\nu$ has underlying set $\mathcal S\times\mathbb Z$, it is not the
   product monoid $\mathcal S\oplus\mathbb Z$: the framing of $Q$ twists the pattern $P$ and is
   scaled by $w(P)^2$ in $P\star Q$. For example, let $P$ be the $(2,1)$-cable pattern
with framing number $0$ and let $K$ be the unknot with framing number $1$. Then $P_1$ is
the closure in $V$ of the $2$-braid $\sigma_1^3$, so
$\varphi_{P,0}([K],1)=([T_{2,3}],4)$, where $T_{2,3}$ is a trefoil. In contrast,
$P(K)$ is an unknot.
\end{rmk}

\appendix

\section{Appendix on homotopy groups of categories}

Given a category $\mathsf{C}$, there is an associated simplicial set $N\mathsf{C}$ called the \emph{nerve} of $\mathsf{C}$. The $n$-simplices of $N\mathsf{C}$, denoted $N \mathsf{C} [n]$, or alternatively $(N \mathsf{C})_n$, given by an (ordered) $n$-tuple of composable morphisms in $\mathsf{C}$.  The zero simplices, $N \mathsf{C}[0]$, are simply given by the collection of objects of $\mathsf{C}$.\footnote{We will neglect size issues in this appendix.  If the category $\mathsf{C}$ is not small, then one can use the Grothendieck universes and/or the arithmetic of cardinals and the resulting notions of relative smallness in almost all situations.} Note that we can describe $N \mathsf{C}[n]$ as an $n$-fold fiber product using the source and target maps $s,t \colon \mathop{\mathrm{Mor}} \mathsf{C} \to \mathop{\mathrm{Obj}} \mathsf{C}$, e.g., for 2-simplices

\begin{center}
\begin{tikzcd}
N \mathcal{C}[2] \arrow[r] \arrow[d]
\arrow[dr, phantom, "\scalebox{1.5}{$\lrcorner$}" , very near start, color=black]
& \mathop{\mathrm{Mor}} \mathsf{C} \arrow[d,"s"] \\
\mathop{\mathrm{Mor}} \mathsf{C} \arrow[r, "t"] & \mathop{\mathrm{Obj}} \mathsf{C} \\
\end{tikzcd}
\end{center}

Now, as simplicial sets are an equivalent way to describe topological spaces, one would expect them to have homotopy groups.  Indeed this is the case, provided that the simplicial set $X[\bullet]$ is \emph{Kan}.  The \emph{Kan condition} is an explicit lifting condition defined in terms of horns of simplices, most relevant for us is the following.

\begin{lem}
Let $\mathsf{C}$ be a category.  The simplicial set $N\mathsf{C}$ is Kan if and only if $\mathsf{C}$ is a groupoid.
\end{lem}

In the absence of the Kan condition, simplicial homotopy does not define an equivalence relation.  Fortunately, one can replace any simplicial set by a Kan complex which is (weakly) equivalent. One can even do so functorially.

\begin{lem}\label{lem:exinfty}
There is an endofunctor on Simplicial sets, $\mathop{\mathrm{Ex^\infty}}$, such that if $X$ is a simplicial set, then
\begin{itemize}
\item[(a)] $\mathop{\mathrm{Ex^\infty}} X$ is Kan; and
\item[(b)] The natural map $X \to \mathop{\mathrm{Ex^\infty}} X$ is a (natural) weak equivalence.
\end{itemize}
\end{lem}

Now we can define simplicial homotopy groups.

\begin{defn}
Let $X$ be a simplicial set which satisfies the Kan condition.  The $0th$ \emph{homotopy group} of $X$, $\pi_0 (X)$, is the set of equivalence classes $X[0]/\sim$, where $a \sim b$ if and only if there exists $f \in X[1]$ such that $d_0 (f) = a$ and $d_1 (f) = b$, where $d_0, d_1 \colon X[1] \to X[0]$ are the face maps.
\end{defn}

Of course there is no reason why $\pi_0 (X)$ should actually be a group, but it is customary to use this language just like in topological spaces. If one thinks of 0-simplices as points of $X$ and 1-simplices, $f \in X[1]$, as paths, then $\pi_0 (X)$ is just the ``path components" of $X$.  For a general simplicial set the existence of a 1-simplex between 0-simplices can fail to be an equivalence relation, but for Kan simplicial sets, this is an equivalence relation.  (Actually, as we will see below, slightly less than the Kan condition is needed to define $\pi_0(X)$.)

\begin{lem}\label{lem:monoidal}
Let $(\mathsf{C}, \otimes)$ be a monoidal category, then $\pi_0 (\mathsf{C})$ is a unital monoid.  Moreover, if every object in $\mathsf{C}$ is invertible, then $\pi_0 (\mathsf{C})$ is a group.
\end{lem}

\begin{defn}
Let $X$ be a simplicial set and $n \ge 1$.  For $x \in X[0]$ define the $nth$ \emph{homotopy group} of $X$, based at $x$, $\pi_n (X,x)$ to be the set of equivalence classes of simplicial maps $\alpha \colon \Delta^n \to X$ which collapse the boundary of the standard $n$-simplex to the 0-simplex $x$, subject to the simplicial homotopy.  That is, two maps $\alpha$ and $\beta$ are equivalent if there exists a simplicial map $\eta \colon \Delta^n \times \Delta^1 \to X$ which restricts to $\alpha$ and $\beta$, i.e., the following diagrams commute

\begin{center}
\begin{tikzcd}
\Delta^n \ar[d,hookrightarrow,swap,"i_0"] \ar[dr,"\alpha"]\\
\Delta^n \times \Delta^1 \ar[r,near start,"\eta"] & X\\
\Delta^n \ar[u,hookrightarrow,"i_1"] \ar[ur,swap,"\beta"]
\end{tikzcd}
\hspace{0.5in}
and
\hspace{0.5in}
\begin{tikzcd}
\partial \Delta^n \times \Delta^1 \ar[r] \ar[d,hookrightarrow] & \Delta^0 \ar[d,"\langle x \rangle"]\\
\Delta^n \times \Delta^1 \ar[r,"\eta"] & X.
\end{tikzcd}
\end{center}

\end{defn}

We readily extend these definitions to define the homotopy groups of a category.

\begin{defn}
Let $\mathsf{C}$ be a category.  Define the \emph{homotopy groups} of $\mathsf{C}$ to be the homotopy groups of $\mathop{\mathrm{Ex^\infty}} N \mathsf{C}$.
\end{defn}

\begin{ex}
As noted above, if $\mathsf{C}$ is a groupoid, then $N \mathsf{C}$ is Kan, so no replacement is needed to define homotopy groups. (That is, one can show that if a simplicial set $X$ is Kan, then the homotopy groups of $X$ and $\mathop{\mathrm{Ex^\infty}} X$ are canonically isomorphic.) One can verify that $\pi_0 (\mathsf{C})$ is just the isomorphism classes of objects; for $c \in \mathop{\mathrm{Obj}} \mathsf{C}$, $\pi_1 (\mathsf{C}, c)$ is the automorphism group of the object $c$; and $\pi_n (\mathsf{C}, c) = 0$ for $n \ge 2$. So for $G$ a finite group, $N \mathsf{B} G$ is a (simplicial) $K(G,1)$.  

For example, let $G$ be a group, to see that $\pi_1 (N \mathsf{B} G) \cong G$ (as sets), we observe that the data of a map $\alpha \colon \Delta^1 \to N \mathsf{B} G$ is just an element of the group $G$, so we will identify two such maps with their images $\alpha, \beta \in G$.  A homotopy between $\alpha$ and $\beta$ will be a map of the ``square" $\Delta^1 \times \Delta^1$ satisfying the diagrams above (since products are computed level-wise in simplicial sets), i.e., $\gamma \in G$ and two  2-simplices as indicated by the following picture

\begin{center}
\begin{tikzpicture}[ball/.style={circle,fill, draw},>=LaTeX]
\node[ball] (ul) at (0,0) {};
\node[ball] (ur) at (4,0) {};
\node[ball] (ll) at (0,-4) {};
\node[ball] (lr) at (4,-4) {};
\draw[very thick] (ul) -- (ur) node[midway,above] {$\beta$};
\draw[very thick] (ul) --(ll) node[midway,left] {$e$};
\draw[very thick] (ur)--(lr) node[midway,right] {$e$};
\draw[very thick] (ll) -- (lr) node[midway,below] {$\alpha$};
\draw[very thick] (ll)--(ur) node[midway,above] {$\gamma\;$};
\end{tikzpicture}
\end{center}

\noindent
That the bottom right  2-simplex is fillable means that $\gamma = e\alpha=\alpha$, while that the top left  2-simplex requires that $\gamma=\beta e=\beta$, hence there exists such a diagram, and corresponding homotopy, if and only if $\alpha=\beta$.  For further discussion and examples, see \cite{Fried12}.
\end{ex}

There are functors between the categories of simplicial sets and that of topological spaces.  \emph{Geometric realization} takes a simplicial set, $X$, and produces a topological space $\lvert X \rvert$.  While the \emph{singular simplicial set} of a topological space, $\mathop{\mathrm{Sing}}(Y)$ is a Kan simplicial set. As one might hope, these functors (both ways) induce isomorphisms on homotopy groups.

To this point, all the definitions and results of this section are classical and can be found in the first part of the canonical reference \cite{GoerssJardine}.  For the application to concordance categories, we will need one additional result.

\begin{prop}\label{prop:pi0}
Let $\mathsf{C}$ be a category such that the existence of a morphism between objects defines an equivalence relation, i.e., $\mathop{\mathrm{Mor}} \mathsf{C} \subset \mathop{\mathrm{Obj}} \mathsf{C} \times \mathop{\mathrm{Obj}} \mathsf{C}$ defines an equivalence relation.  Then, $\pi_0 (\mathsf{C}) \cong \mathop{Obj} \mathsf{C} / \sim$, where for objects $A,B$, $A \sim B$ if (and only if) there is morphism $f \colon A \to B$, i.e., $\mathrm{Hom}_\mathsf{C} (A,B) \neq \emptyset$.
\end{prop}

\begin{proof}
This is a direct check using the definition of $\mathop{\mathrm{Ex}^\infty}$ as in Chapter 3, Section 4 of \cite{GoerssJardine}.
\end{proof}

\bibliographystyle{plain}
\bibliography{refs}

@article{Davis_2016,
   title={Satellite operators as group actions on knot concordance},
   volume={16},
   ISSN={1472-2747},
   url={http://dx.doi.org/10.2140/agt.2016.16.945},
   DOI={10.2140/agt.2016.16.945},
   number={2},
   journal={Algebraic \& Geometric Topology},
   publisher={Mathematical Sciences Publishers},
   author={Davis, Christopher W and Ray, Arunima},
   year={2016},
   month=apr, pages={945–969} 
}

@article {MeilhanYasuhara,
    AUTHOR = {Meilhan, Jean-Baptiste and Yasuhara, Akira},
     TITLE = {Link concordances as surfaces in 4-space and the
              four-dimensional {M}ilnor invariants},
   JOURNAL = {Indiana Univ. Math. J.},
  FJOURNAL = {Indiana University Mathematics Journal},
    VOLUME = {71},
      YEAR = {2022},
    NUMBER = {6},
     PAGES = {2647--2669},
      ISSN = {0022-2518,1943-5258},
   MRCLASS = {57K10 (57K45)},
  MRNUMBER = {4530052},
MRREVIEWER = {William\ Rushworth},
}

@book {GoerssJardine,
    AUTHOR = {Goerss, Paul G. and Jardine, John F.},
     TITLE = {Simplicial homotopy theory},
    SERIES = {Modern Birkh\"auser Classics},
      NOTE = {Reprint of the 1999 edition [MR1711612]},
 PUBLISHER = {Birkh\"auser Verlag, Basel},
      YEAR = {2009},
     PAGES = {xvi+510},
      ISBN = {978-3-0346-0188-7},
   MRCLASS = {55U10 (18G55)},
  MRNUMBER = {2840650},
       DOI = {10.1007/978-3-0346-0189-4},
       URL = {https://doi.org/10.1007/978-3-0346-0189-4},
}

@article {FoxMilnor,
    AUTHOR = {Fox, Ralph H. and Milnor, John W.},
     TITLE = {Singularities of {$2$}-spheres in {$4$}-space and cobordism of
              knots},
   JOURNAL = {Osaka J.~Math.},
  FJOURNAL = {Osaka Mathematical Journal},
    VOLUME = {3},
      YEAR = {1966},
     PAGES = {257--267},
      ISSN = {0388-0699},
   MRCLASS = {55.20 (57.00)},
  MRNUMBER = {211392},
MRREVIEWER = {C.\ H.\ Giffen},
       URL = {http://projecteuclid.org/euclid.ojm/1200691730},
}

@article {Bud10,
    AUTHOR = {Budney, Ryan},
     TITLE = {Topology of knot spaces in dimension 3},
   JOURNAL = {Proc. Lond. Math. Soc. (3)},
  FJOURNAL = {Proceedings of the London Mathematical Society. Third Series},
    VOLUME = {101},
      YEAR = {2010},
    NUMBER = {2},
     PAGES = {477--496},
      ISSN = {0024-6115,1460-244X},
   MRCLASS = {57R40 (57M25 57M50 57R50)},
  MRNUMBER = {2679699},
MRREVIEWER = {Gabriela\ Hinojosa},
       DOI = {10.1112/plms/pdp058},
       URL = {https://doi.org/10.1112/plms/pdp058},
}

@article {Endo,
    AUTHOR = {Endo, Hisaaki},
     TITLE = {Linear independence of topologically slice knots in the smooth
              cobordism group},
   JOURNAL = {Topology Appl.},
  FJOURNAL = {Topology and its Applications},
    VOLUME = {63},
      YEAR = {1995},
    NUMBER = {3},
     PAGES = {257--262},
      ISSN = {0166-8641,1879-3207},
   MRCLASS = {57M25 (57N70)},
  MRNUMBER = {1334309},
MRREVIEWER = {Sergey\ S.\ Anisov},
       DOI = {10.1016/0166-8641(94)00062-8},
       URL = {https://doi.org/10.1016/0166-8641(94)00062-8},
}

@incollection {KharlamovTuraev,
    AUTHOR = {Kharlamov, V. M. and Turaev, V. G.},
     TITLE = {On the definition of the {$2$}-category of {$2$}-knots},
 BOOKTITLE = {Mathematics in {S}t.\ {P}etersburg},
    SERIES = {Amer. Math. Soc. Transl. Ser. 2},
    VOLUME = {174},
     PAGES = {205--221},
 PUBLISHER = {Amer. Math. Soc., Providence, RI},
      YEAR = {1996},
      ISBN = {0-8218-0559-2},
   MRCLASS = {18D05 (57M25)},
  MRNUMBER = {1386661},
MRREVIEWER = {R.\ H.\ Street},
       DOI = {10.1090/trans2/174/15},
       URL = {https://doi.org/10.1090/trans2/174/15},
}

@misc{Joseph,
  author        = {Joseph, Jason},
  title         = {0-concordance of knotted surfaces and {A}lexander ideals},
  year          = {2019},
  eprint        = {1911.13112},
  archivePrefix = {arXiv},
  primaryClass  = {math.GT},
  note={preprint, arXiv:1911.13112}
}

@article {HPC,
    AUTHOR = {Hedden, Matthew and Pinz\'on-Caicedo, Juanita},
     TITLE = {Satellites of infinite rank in the smooth concordance group},
   JOURNAL = {Invent. Math.},
  FJOURNAL = {Inventiones Mathematicae},
    VOLUME = {225},
      YEAR = {2021},
    NUMBER = {1},
     PAGES = {131--157},
      ISSN = {0020-9910,1432-1297},
   MRCLASS = {57N70 (57K10)},
  MRNUMBER = {4270665},
MRREVIEWER = {Christopher\ William\ Davis},
       DOI = {10.1007/s00222-020-01026-w},
       URL = {https://doi.org/10.1007/s00222-020-01026-w},
}

@article {Hom14,
    AUTHOR = {Hom, Jennifer},
     TITLE = {The knot {F}loer complex and the smooth concordance group},
   JOURNAL = {Comment. Math. Helv.},
  FJOURNAL = {Commentarii Mathematici Helvetici. A Journal of the Swiss
              Mathematical Society},
    VOLUME = {89},
      YEAR = {2014},
    NUMBER = {3},
     PAGES = {537--570},
      ISSN = {0010-2571,1420-8946},
   MRCLASS = {57M25 (57R58)},
  MRNUMBER = {3260841},
MRREVIEWER = {Tye\ Lidman},
       DOI = {10.4171/CMH/326},
       URL = {https://doi.org/10.4171/CMH/326},
}

@misc{Hedden,
  author       = {Hedden, Matthew},
  title        = {Problem Session},
  howpublished = {Conference on 4-Manifolds and Knot Concordance, MPIM, Bonn},
  month        = {October},
  year         = {2016},
  note         ={\url{https://people.brandeis.edu/~aruray/4manifoldsconference/}}
}

@article {JKM,
    AUTHOR = {Johanningsmeier, Randall and Kim, Hillary and Miller, Allison
              N.},
     TITLE = {A partial resolution of {H}edden's conjecture on satellite
              homomorphisms},
   JOURNAL = {Math. Proc. Cambridge Philos. Soc.},
  FJOURNAL = {Mathematical Proceedings of the Cambridge Philosophical
              Society},
    VOLUME = {180},
      YEAR = {2026},
    NUMBER = {1},
     PAGES = {93--104},
      ISSN = {0305-0041,1469-8064},
   MRCLASS = {57K10 (57M12)},
  MRNUMBER = {5004049},
       DOI = {10.1017/S0305004125101485},
       URL = {https://doi.org/10.1017/S0305004125101485},
}

@article {HeddenKirk,
    AUTHOR = {Hedden, Matthew and Kirk, Paul},
     TITLE = {Instantons, concordance, and {W}hitehead doubling},
   JOURNAL = {J. Differential Geom.},
  FJOURNAL = {Journal of Differential Geometry},
    VOLUME = {91},
      YEAR = {2012},
    NUMBER = {2},
     PAGES = {281--319},
      ISSN = {0022-040X,1945-743X},
   MRCLASS = {57M25},
  MRNUMBER = {2971290},
       URL = {http://projecteuclid.org/euclid.jdg/1344430825},
}

@article {Fried12,
    AUTHOR = {Friedman, Greg},
     TITLE = {Survey article: {A}n elementary illustrated introduction to
              simplicial sets},
   JOURNAL = {Rocky Mountain J. Math.},
  FJOURNAL = {The Rocky Mountain Journal of Mathematics},
    VOLUME = {42},
      YEAR = {2012},
    NUMBER = {2},
     PAGES = {353--423},
      ISSN = {0035-7596,1945-3795},
   MRCLASS = {55U10 (18G30)},
  MRNUMBER = {2915498},
MRREVIEWER = {Beno\^it\ Fresse},
       DOI = {10.1216/RMJ-2012-42-2-353},
       URL = {https://doi.org/10.1216/RMJ-2012-42-2-353},
}

@article {BaezLangford,
    AUTHOR = {Baez, John C. and Langford, Laurel},
     TITLE = {Higher-dimensional algebra. {IV}. 2-tangles},
   JOURNAL = {Adv. Math.},
  FJOURNAL = {Advances in Mathematics},
    VOLUME = {180},
      YEAR = {2003},
    NUMBER = {2},
     PAGES = {705--764},
      ISSN = {0001-8708,1090-2082},
   MRCLASS = {57M25},
  MRNUMBER = {2020556},
MRREVIEWER = {Dmitri\ A.\ Nikshych},
       DOI = {10.1016/S0001-8708(03)00018-5},
       URL = {https://doi.org/10.1016/S0001-8708(03)00018-5},
}

@article {CimasoniConway,
    AUTHOR = {Cimasoni, David and Conway, Anthony},
     TITLE = {A {B}urau-{A}lexander 2-functor on tangles},
   JOURNAL = {Fund. Math.},
  FJOURNAL = {Fundamenta Mathematicae},
    VOLUME = {240},
      YEAR = {2018},
    NUMBER = {1},
     PAGES = {51--79},
      ISSN = {0016-2736,1730-6329},
   MRCLASS = {57M25 (18D05)},
  MRNUMBER = {3720918},
MRREVIEWER = {R.\ H.\ Street},
       DOI = {10.4064/fm274-11-2016},
       URL = {https://doi.org/10.4064/fm274-11-2016},
}

@incollection {Lurie,
    AUTHOR = {Lurie, Jacob},
     TITLE = {On the classification of topological field theories},
 BOOKTITLE = {Current developments in mathematics, 2008},
     PAGES = {129--280},
 PUBLISHER = {Int. Press, Somerville, MA},
      YEAR = {2009},
      ISBN = {978-1-57146-139-1},
   MRCLASS = {57R56 (18D10 18G30 57R15 57R75)},
  MRNUMBER = {2555928},
MRREVIEWER = {Julia\ Bergner},
}

@article {BaezDolan,
    AUTHOR = {Baez, John C. and Dolan, James},
     TITLE = {Higher-dimensional algebra and topological quantum field
              theory},
   JOURNAL = {J. Math. Phys.},
  FJOURNAL = {Journal of Mathematical Physics},
    VOLUME = {36},
      YEAR = {1995},
    NUMBER = {11},
     PAGES = {6073--6105},
      ISSN = {0022-2488,1089-7658},
   MRCLASS = {18D05 (55P42 57R57)},
  MRNUMBER = {1355899},
       DOI = {10.1063/1.531236},
       URL = {https://doi.org/10.1063/1.531236},
}

@article {Fischer94,
    AUTHOR = {Fischer, Jr., John E.},
     TITLE = {{$2$}-categories and {$2$}-knots},
   JOURNAL = {Duke Math. J.},
  FJOURNAL = {Duke Mathematical Journal},
    VOLUME = {75},
      YEAR = {1994},
    NUMBER = {2},
     PAGES = {493--526},
      ISSN = {0012-7094,1547-7398},
   MRCLASS = {18D05 (18D10 57Q45)},
  MRNUMBER = {1290200},
MRREVIEWER = {David\ N.\ Yetter},
       DOI = {10.1215/S0012-7094-94-07514-5},
       URL = {https://doi.org/10.1215/S0012-7094-94-07514-5},
}

@article {DK80,
    AUTHOR = {Dwyer, W. G. and Kan, D. M.},
     TITLE = {Calculating simplicial localizations},
   JOURNAL = {J. Pure Appl. Algebra},
  FJOURNAL = {Journal of Pure and Applied Algebra},
    VOLUME = {18},
      YEAR = {1980},
    NUMBER = {1},
     PAGES = {17--35},
      ISSN = {0022-4049,1873-1376},
   MRCLASS = {55U35 (18D20)},
  MRNUMBER = {578563},
MRREVIEWER = {Timothy\ Porter},
       DOI = {10.1016/0022-4049(80)90113-9},
       URL = {https://doi.org/10.1016/0022-4049(80)90113-9},
}

@misc{AyalaFrancis,
      title={The Tangle Hypothesis: Dimension 1}, 
      author={David Ayala and John Francis},
      year={2024},
      eprint={2410.23965},
      archivePrefix={arXiv},
      primaryClass={math.AT},
      url={https://arxiv.org/abs/2410.23965},
      note={preprint, arXiv:2410.23965}
}

@article {sunukjian2013surfaces4manifoldsconcordanceisotopy,
    AUTHOR = {Sunukjian, Nathan S.},
     TITLE = {Surfaces in 4-manifolds: concordance, isotopy, and surgery},
   JOURNAL = {Int. Math. Res. Not. IMRN},
  FJOURNAL = {International Mathematics Research Notices. IMRN},
      YEAR = {2015},
    NUMBER = {17},
     PAGES = {7950--7978},
      ISSN = {1073-7928,1687-0247},
   MRCLASS = {57R52 (57R65)},
  MRNUMBER = {3404006},
MRREVIEWER = {J.\ P. E. Hodgson},
       DOI = {10.1093/imrn/rnu187},
       URL = {https://doi.org/10.1093/imrn/rnu187},
}

@article {sunukjian20190concordance2knots,
    AUTHOR = {Sunukjian, Nathan},
     TITLE = {0-concordance of 2-knots},
   JOURNAL = {Proc. Amer. Math. Soc.},
  FJOURNAL = {Proceedings of the American Mathematical Society},
    VOLUME = {149},
      YEAR = {2021},
    NUMBER = {4},
     PAGES = {1747--1755},
      ISSN = {0002-9939,1088-6826},
   MRCLASS = {57K45 (57Q60 57R58)},
  MRNUMBER = {4242329},
MRREVIEWER = {Patrick\ Orson},
       DOI = {10.1090/proc/15198},
       URL = {https://doi.org/10.1090/proc/15198},
}

@article {CRS,
    AUTHOR = {Carter, J. Scott and Rieger, Joachim H. and Saito, Masahico},
     TITLE = {A combinatorial description of knotted surfaces and their
              isotopies},
   JOURNAL = {Adv. Math.},
  FJOURNAL = {Advances in Mathematics},
    VOLUME = {127},
      YEAR = {1997},
    NUMBER = {1},
     PAGES = {1--51},
      ISSN = {0001-8708,1090-2082},
   MRCLASS = {57Q45},
  MRNUMBER = {1445361},
MRREVIEWER = {Seiichi\ Kamada},
       DOI = {10.1006/aima.1997.1618},
       URL = {https://doi.org/10.1006/aima.1997.1618},
}

@article{zeeman1965twisting,
  title={Twisting spun knots},
  author={Zeeman, E. C.},
  journal={Transactions of the American Mathematical Society},
  volume={115},
  pages={471--495},
  year={1965},
  publisher={JSTOR},
  doi={10.1090/S0002-9947-1965-0195085-8}
}

@article{Sumners1971,
author = {Sumners, D.W.},
journal = {Commentarii mathematici Helvetici},
pages = {240-256},
title = {Invertible Knot Cobordisms},
url = {http://eudml.org/doc/139475},
volume = {46},
year = {1971},
}

@article{BSMF_1965__93__225_0,
     author = {Kervaire, Michel A.},
     title = {Les n{\oe}uds de dimensions sup\'erieures},
     journal = {Bulletin de la Soci\'et\'e Math\'ematique de France},
     pages = {225--271},
     year = {1965},
     publisher = {Soci\'et\'e math\'ematique de France},
     volume = {93},
     doi = {10.24033/bsmf.1624},
     mrnumber = {32 #6479},
     zbl = {0141.21201},
     language = {fr},
     url = {https://www.numdam.org/articles/10.24033/bsmf.1624/}
}

@phdthesis{melvin1977blowing,
  author       = {Melvin, Paul},
  title        = {Blowing up and down in 4-manifolds},
  school       = {University of California, Berkeley},
  year         = {1977},
  note         = {ProQuest LLC},
  pages        = {1--73}
}

@article{Cha_2010,
   title={The cobordism group of homology cylinders},
   volume={147},
   ISSN={1570-5846},
   url={http://dx.doi.org/10.1112/S0010437X10004975},
   DOI={10.1112/s0010437x10004975},
   number={3},
   journal={Compositio Mathematica},
   publisher={Cambridge University Press (CUP)},
   author={Cha, Jae Choon and Friedl, Stefan and Kim, Taehee},
   year={2011},
   month=Sept, pages={914–942} 
}

@article{Murasugi,
  author   = {Murasugi, Kunio},
  title    = {On a certain numerical invariant of link types},
  journal  = {Trans. Amer. Math. Soc.},
  fjournal = {Transactions of the American Mathematical Society},
  volume   = {117},
  year     = {1965},
  pages    = {387--422},
  doi      = {10.1090/S0002-9947-1965-0171275-5},
  mrnumber = {171275}
}

@article{Tristram,
  author   = {Tristram, A. G.},
  title    = {Some cobordism invariants for links},
  journal  = {Proc. Cambridge Philos. Soc.},
  fjournal = {Proceedings of the Cambridge Philosophical Society},
  volume   = {66},
  number   = {2},
  year     = {1969},
  pages    = {251--264},
  doi      = {10.1017/S0305004100044947}
}

@article{FNOP,
  author        = {Friedl, Stefan and Nagel, Matthias and Orson, Patrick and Powell, Mark},
  title         = {Satellites and concordance of knots in 3-manifolds},
  journal       = {Trans. Amer. Math. Soc.},
  fjournal      = {Transactions of the American Mathematical Society},
  volume        = {371},
  number        = {4},
  year          = {2019},
  pages         = {2279--2306},
  doi           = {10.1090/tran/7313},
  eprint        = {1611.09114},
  archivePrefix = {arXiv},
  primaryClass  = {math.GT}
}

@article{Gordon,
  author   = {Gordon, C. McA.},
  title    = {Dehn surgery and satellite knots},
  journal  = {Trans. Amer. Math. Soc.},
  fjournal = {Transactions of the American Mathematical Society},
  volume   = {275},
  number   = {2},
  year     = {1983},
  pages    = {687--708},
  doi      = {10.2307/1999046}
}
\end{document}